\documentclass[letterpaper, 10 pt, conference]{ieeeconf}  
\IEEEoverridecommandlockouts                      
\usepackage{graphicx}
\usepackage{amsmath}
\usepackage{amssymb}
\usepackage{bm}
\usepackage{float}
\usepackage{caption}
\usepackage{soul}
\usepackage[dvipsnames]{xcolor}

\usepackage[colorlinks]{hyperref}
\definecolor{dgreen}{rgb}{0.01, 0.75, 0.24}
\definecolor{ultragreen}{rgb}{0.125, 0.45, 0.125}
\hypersetup{colorlinks=true, citecolor=dgreen, linkcolor=ultragreen, urlcolor=green}

\title{\LARGE \bf
Mitigating Covariance Growth in Dynamic State Estimation during Measurement Outages: A Data-driven Sensor Emulator Approach
}

\author{Raja Abhishek Appana$^{1}$ and Mrinal Kumar$^{2}$
\thanks{$^{1}$Graduate Research Assistant, Department of Mechanical and Aerospace Engineering, The Ohio State University, Columbus, OH 43210 USA
        {\tt\small appana.3@osu.edu}}%
\thanks{$^{2}$Professor, Department of Mechanical and Aerospace Engineering, Elizabeth M. Tinkham Endowed Chair of Aeronautics and Astronautics. The Ohio State University, Columbus, OH 43210 USA}%
}

\begin{document}

\maketitle
\thispagestyle{empty}
\pagestyle{empty}

\begin{abstract}
Real-time monitoring of systems using dynamic state estimation (DSE) techniques harbors various challenges that affect filter stability. Specifically, during measurement outages, open-loop state propagation using the best known process models can result in the divergence of error covariance. To resolve this issue, this paper presents a novel DSE framework that features a data-driven sensor emulator model based on Koopman operator theory. During outages, this surrogate model generates synthetic measurements that are integrated with the reference dynamics model predictions in the same data assimilation structure as for the real sensor data. By maintaining continuous correction, the framework mitigates error covariance growth and prevents filter divergence. Numerical simulations on the Lorenz 63 and the Lorenz 96 systems demonstrate that the proposed sensor emulator framework improves state estimation accuracy and maintains filter stability over conventional open-loop state propagation.
\end{abstract}

\section{INTRODUCTION} \label{sec:Intro}

Dynamic state estimation (DSE) is crucial to maintain performance and safety in real-world engineering applications. Consider the example of satellite tracking using traditional ground-based optical sensors. Firstly, the optical sensor can measure only the azimuth and elevation (sensing limitations), requiring additional range measurement to localize the position accurately. Secondly, a ground-based sensor has a limited operational capability, leading to frequent outages when a satellite passes out of view, becomes occluded, or when the atmospheric conditions are unfavorable. During these measurement outages, the filter can diverge, resulting in failure to reacquire the satellite when tracking resumes \cite{jones2014labeled}. Likewise, large sensing noise and modeling errors resulting from system complexity create many failure modalities. State estimators, especially those based on finite closure, e.g., the extended Kalman filter (Gaussian closure), depend on a combination of accurate dynamics and sufficiently frequent measurements to maintain a consistent estimate of the state. Similar disruptions occur across various domains, including object occlusion from LiDAR in autonomous driving \cite{li2020lidar}, radar masking maneuvers to prevent target tracking\cite{mertens2008ground}, battery SOC estimation in EVs\cite{balasingam2020battery}, and communication outages in a fleet of connected autonomous vehicles \cite{doostmohammadian2024distributed}.

Several strategies have been pursued in the literature to address these challenges and alleviate covariance growth. One prominent approach focuses on improving the predictive accuracy of the process model. Another approach focuses on building robust nonlinear state estimators, in essence, through improved characterization of non-Gaussian state uncertainty. To address the computational burden and modeling inaccuracies inherent in complex physics-based formulations, data-driven predictive techniques that learn the system physics have emerged as effective surrogates. These methods capture nonlinear dynamics directly from data with high fidelity \cite{zhang2019data, strielkowski2023prospects, narayanan2025predictive}. Though a promising alternative, these methods are highly sensitive to measurement noise \cite{brunton2016discovering} and exhibit poor generalization beyond the training data \cite{karniadakis2021physics}.

Data-driven surrogate dynamic models are used in state estimators to address the computational burden and modeling errors introduced by analytical process models derived from first principles. Aguirre et al. \cite{aguirre2005using} trained a nonlinear autoregressive moving average (ARMA) model on Lorenz attractor data and employed it as the prediction model within the unscented Kalman filter (UKF). In recent years, Koopman operator theory has emerged as a powerful framework for representing complex nonlinear dynamics in linear form. Surana et al. \cite{surana2016koopman, surana2016linear, surana2020koopman} introduced the Koopman operator-based KF (KKF), demonstrating that the data-driven nature of the operator makes it suitable for observing nonlinear dynamics using a linear KF. Further advancements to Koopman theory using autoencoders increased the predictive capability of the Koopman-based methods to forecast dynamical systems \cite{nayak2025temporally}. Additionally, Yang et al. \cite{yang2025data} combined extended dynamic mode decomposition with control (EDMDc) with an extended Kalman filter (EKF) and demonstrated that the data-driven methods outperform the traditional model-based approaches for state estimation in complex power systems.

On the other hand, current research into nonlinear state estimators focuses on developing stable filtering algorithms under sporadic measurement updates and/or subpar process models. Netto et al. \cite{netto2018robust} propose a robust data-driven Koopman Kalman filter to improve the convergence rate in power systems DSE. Adaptive filters with noise and parameter tuning approaches \cite{stengel1994optimal, haykin2004kalman, rahimi2015enhanced} apply techniques to tune the levels of measurement noise and/or modeling uncertainties when the filter starts to diverge. Particle Gaussian mixture (PGM) filters \cite{raihan2016particle, chen2018conditional} and Hybrid PGM filters \cite{raihan2018particle, paranjape2026hybrid} have been proposed to handle uncertainty across various state estimation applications. Observer designs for infinite-dimensional systems (represented by PDEs) are developed by solving the continuous operator Riccati equation directly to preserve stability and bound covariance error \cite{afshar2023extended, pagani2017efficient}.

While these studies advance the field of DSE, the challenge of maintaining filter stability and accuracy during measurement outages remains unaddressed. In this work, we propose a novel approach to ensure stable state estimation despite access to only an approximate process model, extended periods of measurement outages, and high sensing noise. Instead of attempting to learn an improved dynamic model for state prediction, we retain the best available process model and employ the EKF framework for state estimation. In the rest of this manuscript, the best available process model is referred to as the \textit{reference dynamics model}. A data-driven surrogate model is trained using the available sensor data to generate synthetic measurements during outages. This surrogate model is referred to as the \textit{sensor emulator}. It is trained using the Hankel dynamic mode decomposition (Hankel DMD) algorithm. Hankel DMD is based on Koopman operator theory and allows us to capture the sensing dynamics by embedding the time-delayed snapshot vectors into the Hankel matrix. During measurement outages, the sensor emulator predictions serve as a substitute for real sensor data and are fused with the reference dynamics model output using the same state estimation framework. The proposed approach is evaluated on the well-known Lorenz 63 and Lorenz 96 models, and the results demonstrate its effectiveness in improving state estimation accuracy while maintaining a low error covariance when compared to the standard open-loop propagation.

The remainder of this paper is organized as follows: Section \ref{sec:Background} provides the necessary theoretical background. Section \ref{sec:Methodology} presents the proposed sensor emulator framework, and Section \ref{sec:Results} validates the approach using benchmark dynamical systems, such as the Lorenz 63 and Lorenz 96 models. Lastly, Section \ref{sec:Conclusion} summarizes the key contributions and future research directions.

\section{BACKGROUND} \label{sec:Background}
The sensor-emulation methodology proposed in this paper uses the Hankel dynamic mode decomposition algorithm to build a predictive model for sensor measurements. We then use an extended Kalman filter for state estimation. Owing to space limitations, the theoretical formulation of the EKF is omitted here. Please refer to \cite{gelb1974applied} for a detailed overview.

\subsection{Dynamic Mode Decomposition}
This section provides a brief overview of the Koopman operator theory and Hankel DMD. Consider a discrete-time nonlinear dynamic system given by $\bm{x}(k+1)=f(\bm{x}(k))$. A Koopman operator $\mathcal{K}$ acts linearly on the space of observables $g(\bm{x})$ as shown in Eq. \ref{eq:KO}.
\begin{equation}\label{eq:KO}
    \mathcal{K}g(\bm{x}(k)) \triangleq (g \circ f)(\bm{x}(k)) = g(\bm{x}(k+1))
\end{equation}

The Koopman operator is infinite-dimensional. Data-driven methods such as dynamic mode decomposition are used to obtain a finite-dimensional approximation. DMD operates on a pair of matrices shown in Eq. \ref{eq:DMD_1}, which are constructed by sampling the state vectors at consecutive time instants. We have, without loss of generality,
\begin{equation}\label{eq:DMD_1}
\begin{split}
    \mathbf{X}_k &= \begin{bmatrix}
        \bm{x}(k) & \bm{x}(k+1) & \cdots & \bm{x}(k+s-1)
    \end{bmatrix} \\
    \mathbf{X}_{k+1} &= \begin{bmatrix}
        \bm{x}(k+1) & \bm{x}(k+2) & \cdots & \bm{x}(k+s)
    \end{bmatrix}
\end{split}
\end{equation}

DMD identifies an optimal linear operator $\mathbf{A}$ which establishes the relation shown in Eq. \ref{eq:DMD_2} in a least-squares sense.
\begin{equation}\label{eq:DMD_2}
    \mathbf{X}_{k+1} = \mathbf{A}\mathbf{X}_k
\end{equation}

In practice, the matrices $\mathbf{X}_k$, and $\mathbf{X}_{k+1}$ are rank-deficient. So, SVD-based DMD is used to operate in a lower-dimensional subspace of the data. The number of truncated modes is identified by assuming an energy threshold to obtain the lower-dimensional space, as shown in Eq. \ref{eq:DMD_3}.
\begin{equation}\label{eq:DMD_3}
    \begin{split}
        \mathbf{X}_k &= \mathbf{U}\mathbf{\Sigma}\mathbf{V}^H \approx \tilde{\mathbf{U}}\tilde{\mathbf{\Sigma}}\tilde{\mathbf{V}}^H \\
        \tilde{\mathbf{A}} &= \tilde{\mathbf{U}}^H\mathbf{A}\tilde{\mathbf{U}} = \tilde{\mathbf{U}}^H\mathbf{X}_{k+1}\mathbf{X}_{k}^\dagger\tilde{\mathbf{U}} \approx \tilde{\mathbf{U}}^H\mathbf{X}_{k+1}\tilde{\mathbf{V}}\tilde{\mathbf{\Sigma}}^{-1}
    \end{split}
\end{equation}

The eigendecomposition of $\tilde{\mathbf{A}}$ is performed to extract the global modes, which are then used to predict the DMD state $\hat{\bm{x}}(k)$ at any given time, as shown in Eq. \ref{eq:DMD_4}.
\begin{equation}\label{eq:DMD_4}
    \begin{split}
        \tilde{\mathbf{A}}\mathbf{W} &= \mathbf{W}\Lambda \\
        \mathbf{Z} &= \mathbf{X}_{k+1}\tilde{\mathbf{V}}\tilde{\mathbf{\Sigma}}^{-1}\mathbf{W} \\
        \hat{\bm{x}}(k+1) &= \mathbf{Z}\Lambda^k\mathbf{Z}^\dagger\bm{x}(1)
    \end{split}
\end{equation}

\subsection{Hankel Dynamic Mode Decomposition}
Hankel DMD applies DMD to a time-delayed Hankel matrix to better capture complex system dynamics. The Hankel matrix $\mathbf{H}_k$ with $l$ time-delays can be constructed as shown in Eq. \ref{eq:HDMD_1}.
\begin{equation}\label{eq:HDMD_1}
    \mathbf{H}_k = \begingroup
                    \setlength{\arraycolsep}{2pt}
        \begin{bmatrix}
            \mathbf{X}(k) & \mathbf{X}(k+1) & \cdots & \mathbf{X}(k+l-1)
         \end{bmatrix}^T
    \endgroup \in \mathbb{R}^{nl \times s}
\end{equation}

For a detailed understanding of the DMD techniques, the readers are encouraged to refer to \cite{narayanan2025predictive}.


\section{METHODOLOGY: SENSOR EMULATOR} \label{sec:Methodology}
The focus of this work is to train a sensor emulator to be used in state estimation for mitigating covariance growth during a measurement outage. Consider a continuous-time nonlinear dynamic model in state-space form as shown in Eq. \ref{eq:setup_1}, where $f_{\text{true}}(\cdot)$ represents the true dynamics of the system. The subscript $t$ representing time is dropped for convenience.
\begin{equation}\label{eq:setup_1}
    \dot{\bm{x}} = f_{\text{true}}(\bm{x}) + \bm{w}
\end{equation}

\begin{figure*}[t]
    \centering
    \includegraphics[width=\textwidth]{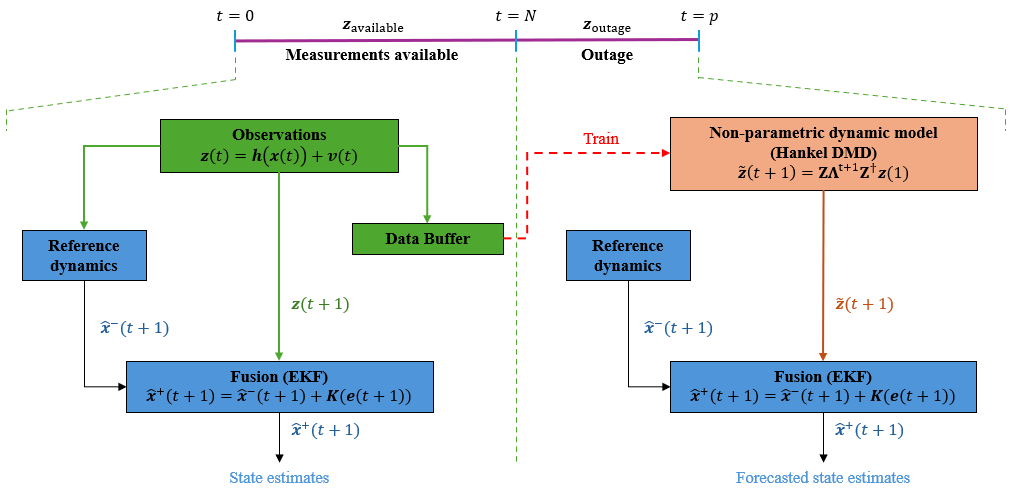}
    \caption{Sensor Emulator framework}
    \label{fig:sensoremulator}
\end{figure*}

In practice, the true dynamics are not known. We choose the best known dynamic model, denoted by $f_{\text{ref}}(\cdot)$, as the process model and call it the \textit{reference dynamics model} (Eq. \ref{eq:setup_2}) to be used in the state estimation framework. The measurement model $h(\cdot)$ provides sensor measurements from the states (Eq. \ref{eq:setup_3}). $\bm{w}$ and $\bm{v}$ represent the process noise and measurement noise, respectively.
\begin{align}
    \dot{\bm{x}} &= f_{\text{ref}}(\bm{x}) + \bm{w} \label{eq:setup_2} \\
    \bm{z} &= h(\bm{x}) + \bm{v} \label{eq:setup_3}
\end{align}

We emphasize that our objective is not to learn $f_{\text{true}}$. Although data-driven and parametric approaches have improved physics learning, state propagation during measurement outages leads to unbounded error growth. For example, certain unmodeled external disturbances such as solar radiation pressure and drag (in low/very low Earth orbit) limit the predictive capability of orbital mechanics models, making satellite reacquisition after outages particularly difficult. The operating regimes outside and during measurement outages are defined as follows:
\begin{itemize}
    \item $\bm{z}_{\text{available}}$: State estimation under standard operating conditions (Regime 1)
    \item $\bm{z}_{\text{outage}}$: State estimation during outages (Regime 2)
\end{itemize}
Without loss of generality, the framework during the two regimes is shown in Figure \ref{fig:sensoremulator}. After measurement outages, whenever the sensor measurements become available again, the framework is switched to the $\bm{z}_{\text{available}}$ regime. As with most of the observed dynamical systems in the real world, this framework is designed to accurately forecast state estimates even when the measurements are partial, i.e., not all possible measurements are recorded.

In regime 1, the typical state estimation framework using an EKF is employed. The sensor outputs ($\bm{z}(t+1)$) are recorded and used directly to compute the innovation error (Eq. \ref{eq:meth_1}) in the EKF, which is subsequently augmented with the apriori state estimate ($\hat{\bm{x}}^-(t+1)$) to obtain a posterior full state estimate ($\hat{\bm{x}}^+(t+1)$). These initial observations can be used to initiate/calibrate the reference dynamics model, if required. Concurrently, the observations are stored in a buffer to train a non-parametric data-driven model.
\begin{equation} \label{eq:meth_1}
    \bm{e}(t+1) = \bm{z}(t+1) - h(\hat{\bm{x}}^-(t+1))
\end{equation}

When data collection ceases, regime 2 is triggered, and the stored data buffer is used to train the sensor emulator model. If the sensor output is logged until $t=N$, the Hankel matrix with $l$ time-delays can be written as shown in Eq. \ref{eq:meth_2}, where $s=N-l$.
\begin{equation}\label{eq:meth_2}
    \mathbf{H}_k = \begingroup
                    \setlength{\arraycolsep}{2pt}
        \begin{bmatrix}
            \bm{z}(k) & \bm{z}(k+1) & \cdots & \bm{z}(k+s-1) \\
            \bm{z}(k+1) & \bm{z}(k+1) & \cdots & \bm{z}(k+s) \\
            \vdots & \vdots & \ddots & \vdots \\
            \bm{z}(k+l-1) & \bm{z}(k+l) & \cdots & \bm{z}(k+l+s-2)
        \end{bmatrix}
    \endgroup
\end{equation}

The DMD operator $\mathbf{A}$ is calculated by finding the least-squares solution of Eq. \ref{eq:meth_3}. Thereafter, the DMD approach elaborated in Section \ref{sec:Background} is used to calculate the $\mathbf{Z}$ and $\mathbf{\Lambda}$ matrices to predict future sensor measurements as shown in Eq. \ref{eq:meth_4}.
\begin{align}
    \mathbf{H}_2 &= \mathbf{A}\mathbf{H}_1 \label{eq:meth_3} \\
    \tilde{\bm{z}}(t+1) &= \mathbf{Z}\Lambda^{t+1}\mathbf{Z}^\dagger\bm{z}(1) \label{eq:meth_4}
\end{align}

These synthetic measurements are used to calculate the innovation error (Eq. \ref{eq:meth_5}) and are fused in the EKF to forecast full state estimates ($\hat{\bm{x}}^+(t+1)$).
\begin{equation} \label{eq:meth_5}
    \bm{e}(t+1) = \tilde{\bm{z}}(t+1) - h(\hat{\bm{x}}^-(t+1))
\end{equation}

Once the object re-enters the sensor's FOV, the framework switches to regime 1, the observations are used to correct the full state estimates, and the latest sensor readings can be used to retrain the sensor emulator. The cycle repeats dynamically whenever an outage occurs.

\section{RESULTS \& DISCUSSION} \label{sec:Results} 
\begin{figure}[H]
    \centering
    \includegraphics[width=\linewidth]{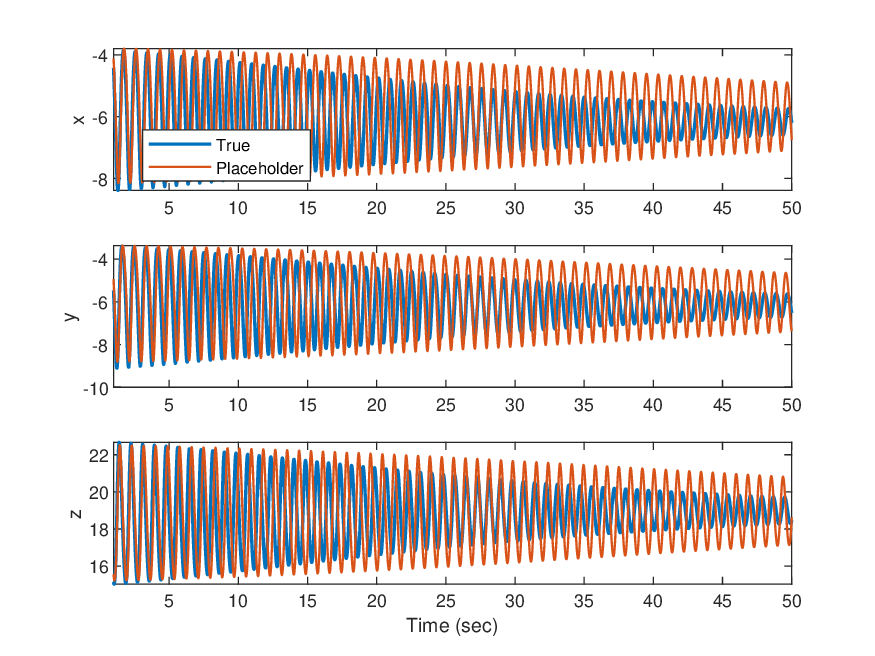}
    \caption{True and Noisy state data for the Lorenz 63 system}
    \label{fig:lorenz63}
\end{figure}

In this section, we consider the non-chaotic nonlinear Lorenz 63 model and a four-state Lorenz 96 model, governed by the continuous differential equations in \eqref{eq:lorenz63_cont} and \eqref{eq:lorenz96_cont}, respectively. The true and reference dynamics models are intentionally configured with mismatched parameter values to simulate modeling error. The reference dynamics model for the Lorenz 63 system differs in the $\beta$ parameter. Figure \ref{fig:lorenz63} shows the difference in state trajectories for the true and reference dynamics models without noise for the Lorenz 63 system. It highlights the error that is introduced by incorrect parameter tuning of the process model.
\begin{center}
    \textbf{Lorenz 63 system} ($dt = 0.025 s$)
\end{center}
\begin{equation}\label{eq:lorenz63_cont}
    \begin{split}
        \dot{x} = \sigma(y-x) &\qquad \sigma_{\text{true}}=\sigma_{\text{ref}} = 10\\
        \dot{y} = x(\rho -z) - y &\qquad \rho_{\text{true}}=\rho_{\text{ref}} = 20\\
        \dot{z} = xy - \beta z &\qquad \beta_{\text{true}} = 2 \qquad \beta_{\text{ref}} = 1.9
    \end{split}
\end{equation}

\begin{center}
    \textbf{Lorenz 96 system} ($dt = 0.01 s$)
\end{center}
\begin{equation}\label{eq:lorenz96_cont}
    \begin{split}
        \dot{x}_1 = (x_2 &- x_3)x_4 - x_1 + F \\
        \dot{x}_2 = (x_3 &- x_4)x_1 - x_2 + F \\
        \dot{x}_3 = (x_4 &- x_1)x_2 - x_3 + F \\
        \dot{x}_4 = (x_1 &- x_2)x_3 - x_4 + F \\
        F_{\text{true}} = 8 & \qquad F_{\text{ref}} = 7.5
    \end{split}
\end{equation}

We assumed that only the first state ($x$) is measured in the Lorenz 63 system, whereas for the Lorenz 96 system, states $x_1$ and $x_3$ are assumed to be measured (Eq. \ref{eq:meas}). Please note that the $H$ in Eq. \ref{eq:meas} is the measurement matrix, and it is different from the Hankel matrix $\mathbf{H}$. A $5\%$ Gaussian noise is added to the true data to simulate measurement noise in both systems.
\begin{equation}\label{eq:meas}
    \begin{split}
        \bm{z}(t) &= H\bm{x}(t) \\
        H_{L63} = \begin{bmatrix}
            1 & 0 & 0
        \end{bmatrix} \quad & \quad
        H_{L96} = \begin{bmatrix}
            1 & 0 & 1 & 0
        \end{bmatrix}
    \end{split}
\end{equation}

During the observation period, the sensor outputs can be augmented using a state estimator (Kalman filter) to infer the full state estimates. This setup yields three distinct possibilities for the training dataset: \begin{itemize}
    \item Variant $1$: Observed noisy data of the measurement(s)
    \item Variant $2$: Filtered data of the measurement(s)
    \item Variant $3$: Estimated data of all the states
\end{itemize}
From these datasets, three predictive models are trained via the Hankel DMD algorithm — two sensor emulators targeting the sensor measurement(s) (Variants $1$ and $2$), and one data-driven model capturing all the states (Variant $3$). In cases where the measurement model is nonlinear, the training dataset for Variant $2$ is obtained using a low-pass filter. Variant $3$ is the classical approach of learning the system physics, as mentioned in Section \ref{sec:Intro}. The hyperparameters for these models are optimized following the methodology proposed in our earlier work \cite{narayanan2023iterative}. For these systems, it is assumed that the data is captured for $140 s$ and $90 s$, respectively, before the measurement outage occurs. These durations are chosen randomly, and the framework has been tested for multiple window lengths.

The three variants are compared to the instance where the last known state estimate during the observational period is propagated forward using the reference dynamics model. To ensure a fair comparison against stochastic filtering methods such as the EKF, a Monte Carlo simulation using $500$ particles is performed to propagate the mean and covariance for the reference model.

\subsection{Results for the Lorenz 63 system}
\begin{figure}[!htbp]
    \centering
    \includegraphics[width=\linewidth]{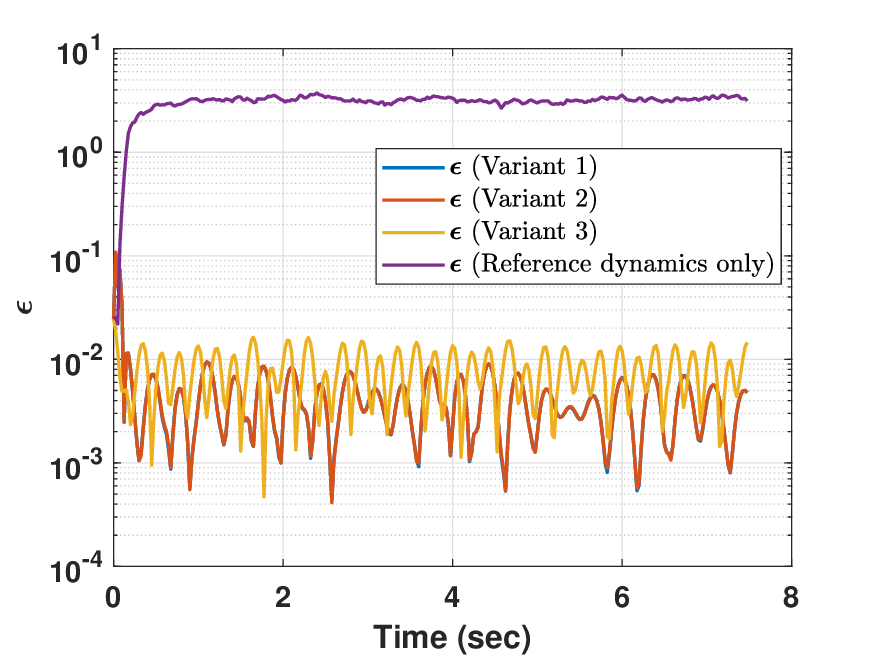}
    \caption{State estimation for the Lorenz 63 system during measurement outage}
    \label{fig:l63_error}
\end{figure}

Figure \ref{fig:l63_error} displays the logarithmic Euclidean norm ($L_2$) of the error vector between the predicted state estimates and the true states for the Lorenz 63 system. The period of measurement outage is assumed to be $7.5 s$. As expected, the reference dynamics model yields higher prediction errors than the proposed variants by $4$ orders of magnitude.

\begin{figure}[!htbp]
    \centering
    \includegraphics[width=\linewidth]{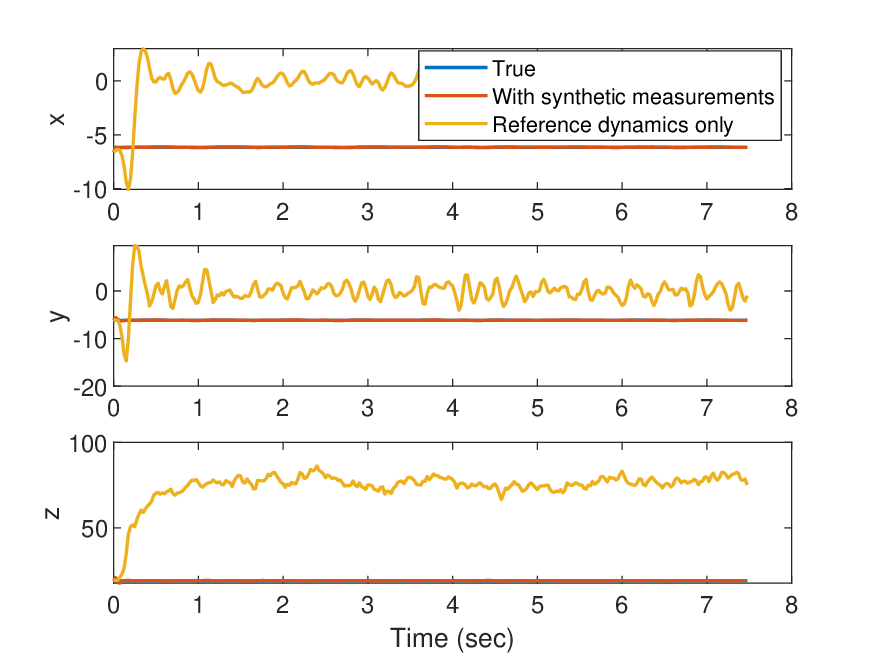}
    \caption{Estimated state trajectories for the Lorenz 63 system during measurement outage}
    \label{fig:l63_pred}
\end{figure}

\begin{figure}[!htbp]
    \centering
    \includegraphics[width=\linewidth]{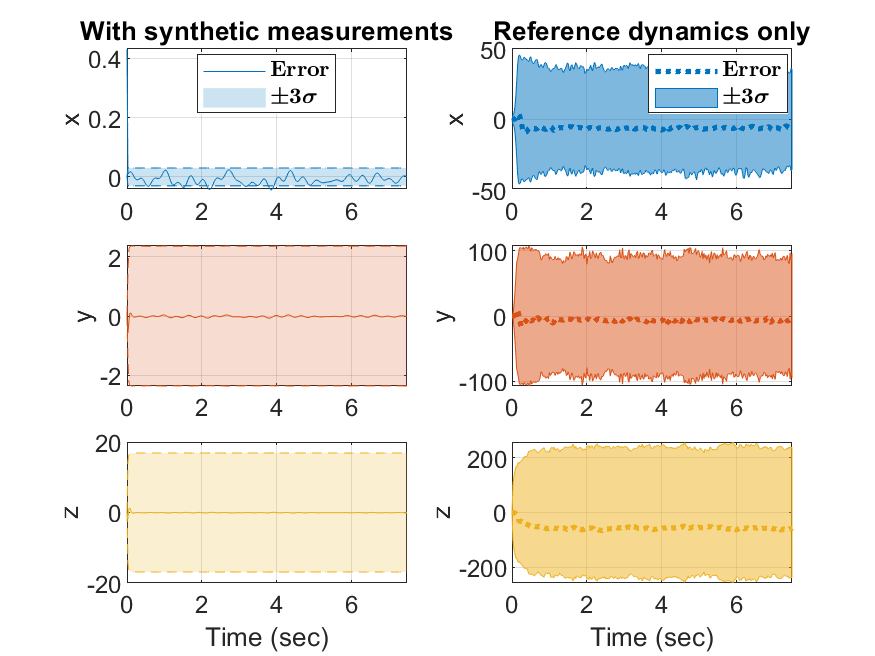}
    \caption{$3\sigma$ error bounds for the Lorenz 63 system states during measurement outage}
    \label{fig:l63_3sigma}
\end{figure}

Variants $1$ and $2$, which implement the sensor emulator approach proposed in this work, perform better than variant $3$ (the physics learning approach) and achieve identical mean error over the prediction window. Similar performance behavior was observed across longer prediction windows as well. For further evaluation, variant $1$ is selected as the preferred sensor emulator model. Figure \ref{fig:l63_pred} compares the estimated state trajectories using the sensor emulator with the true and reference model trajectories, while Figure \ref{fig:l63_3sigma} shows the corresponding $3\sigma$ bounds of the state estimate errors.

The $3\sigma$ bounds for the estimates obtained using synthetic measurements remain tightly constrained, while the reference dynamics model bounds are at least $10$ times higher. This demonstrates that the proposed framework prevents covariance divergence for the state estimates, thereby mitigating filter instability.

\begin{figure}[!htbp]
    \centering
    \includegraphics[width=\linewidth]{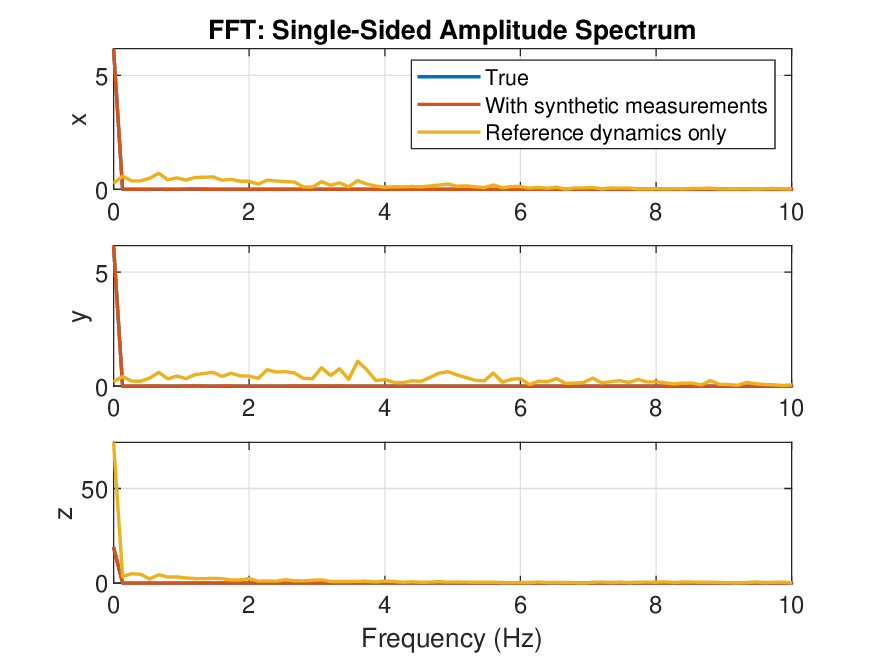}
    \caption{Frequency analysis of the Lorenz 63 system}
    \label{fig:l63_freq}
\end{figure}

To evaluate spectral accuracy, fast Fourier transform analysis is performed on the true data, predicted state estimates, and the reference model output, and is shown in Figure \ref{fig:l63_freq}. 
The sensor emulator framework accurately captures the frequency spectrum of the true system, while the reference dynamics model introduces spurious frequencies. This reiterates the earlier statement that the proposed framework works accurately over longer outage windows as well. The additional frequency components in the reference model data drive the trajectory errors visible in Figure \ref{fig:l63_error}. 

\subsection{Results for the Lorenz 96 system}
\begin{figure}[!htbp]
    \centering
    \includegraphics[width=\linewidth]{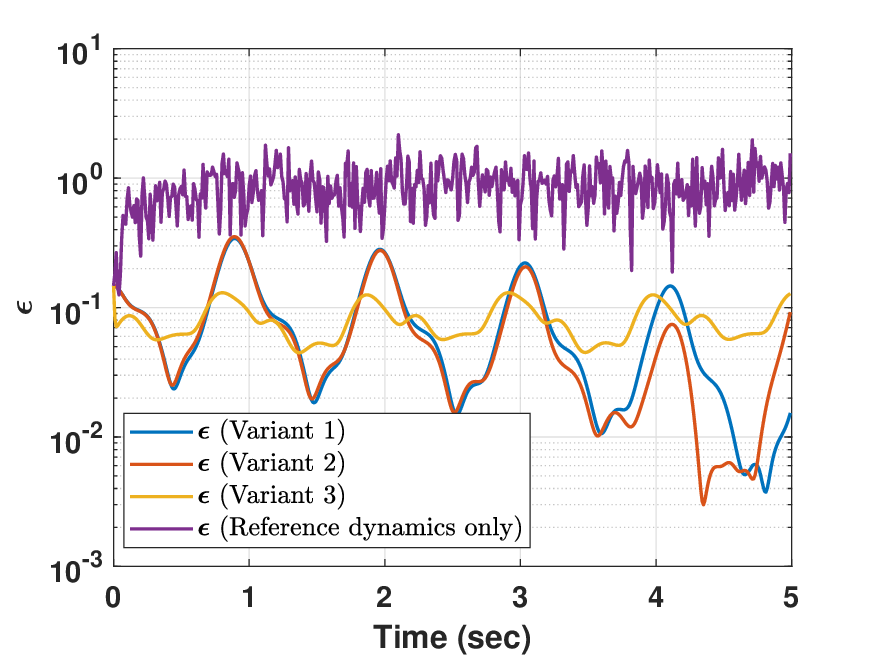}
    \caption{State estimation for the Lorenz 96 system during measurement outage}
    \label{fig:l96_error}
\end{figure}

The Euclidean error norm between the predicted state estimates and the true states for the Lorenz 96 system is shown in Figure \ref{fig:l96_error}. The period of measurement outage is assumed to be $5s$. Similar to the Lorenz 63 system, the reference model performs poorly. The first two variants exhibit similar performance, both outperforming variant $3$. 

\begin{figure}[!htbp]
    \centering
    \includegraphics[width=\linewidth]{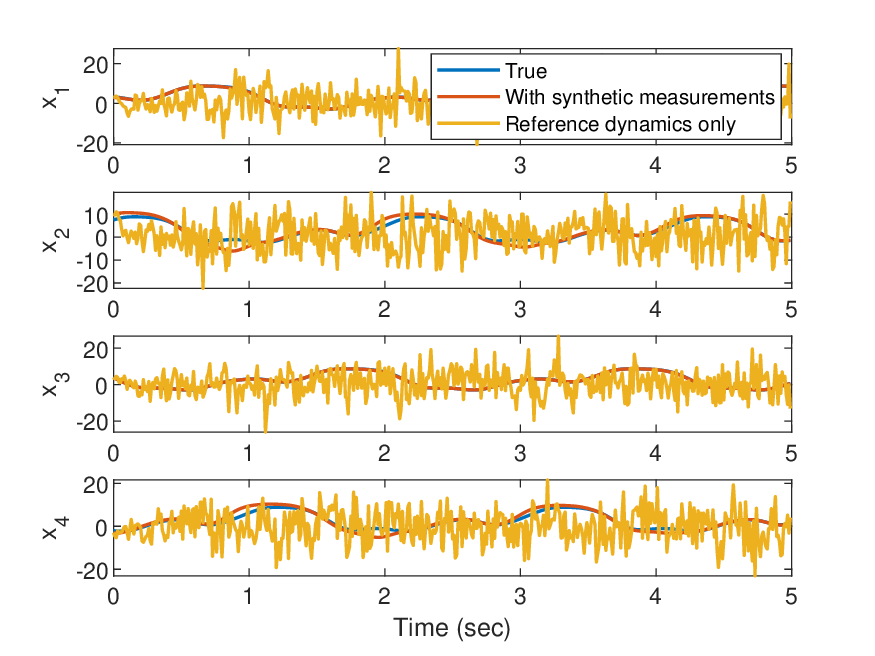}
    \caption{Estimated state trajectories for the Lorenz 96 system during measurement outage}
    \label{fig:l96_pred}
\end{figure}

\begin{figure}[!htbp]
    \centering
    \includegraphics[width=\linewidth]{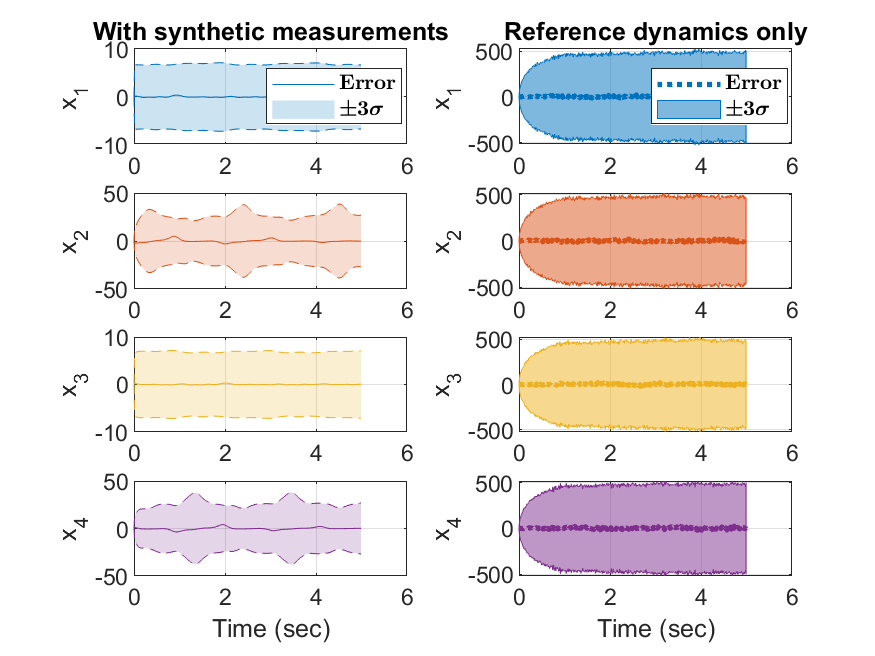}
    \caption{$3\sigma$ error bounds for the Lorenz 96 system states during measurement outage}
    \label{fig:l96_3sigma}
\end{figure}

For subsequent analysis, variant $1$ is chosen as the sensor emulator model for the Lorenz 96 system. Figure \ref{fig:l96_pred} compares the state trajectories estimated by the framework with the true and reference dynamics model trajectories, and Figure \ref{fig:l96_3sigma} shows the $3\sigma$ bounds of the state estimate errors.

The $3\sigma$ bounds for the estimates obtained using the synthetic measurements are $50$ times lower for measured states and $10$ times lower for the unmeasured states when compared to the reference dynamics model $3\sigma$ bounds. Once again, these results validate the usefulness of this framework to maintain tighter error covariance during outages.

\section{CONCLUSION} \label{sec:Conclusion}
This work proposes a sensor emulator-based framework to handle measurement outages in dynamic state estimation scenarios. The proposed framework uses a data-driven Koopman operator-based predictor model to forecast the sensor measurements during outages. The forecasted measurements are fused in a Kalman filter framework with a reference dynamics model to predict the state estimates. The framework is shown to be robust to high measurement uncertainties and modeling errors and maintains a stable error covariance. Two variants of the sensor emulator are compared with a purely data-driven predictive model and a conventional open-loop propagation setup. It is shown that both the sensor emulator variants perform better for both the Lorenz 63 and the Lorenz 96 systems. The sensor emulator approach reduces the predicted state estimate $3\sigma$ error bound by over $90\%$ for both systems. It is shown to accurately capture the frequency content of the true data, thereby exhibiting its capability for longer prediction windows. Future work will focus on mathematically validating the robustness of the framework and testing it on other complex nonlinear systems.





\section*{ACKNOWLEDGMENT}

The authors acknowledge support for this work from the Air Force Office of Scientific Research Grant Award No. FA9550-25-1-0238 under the Astrodynamics Program. The views expressed are those of the author(s) and do not necessarily reflect the official policy or position of the Department of the Air Force, the Department of Defense, or the U.S. government.

\bibliography{references}

@article{zhang2019data,
  title={Data-driven methods for predictive maintenance of industrial equipment: A survey},
  author={Zhang, Weiting and Yang, Dong and Wang, Hongchao},
  journal={IEEE systems journal},
  volume={13},
  number={3},
  pages={2213--2227},
  year={2019},
  publisher={IEEE}
}

@article{strielkowski2023prospects,
  title={Prospects and challenges of the machine learning and data-driven methods for the predictive analysis of power systems: A review},
  author={Strielkowski, Wadim and Vlasov, Andrey and Selivanov, Kirill and Muraviev, Konstantin and Shakhnov, Vadim},
  journal={Energies},
  volume={16},
  number={10},
  pages={4025},
  year={2023},
  publisher={MDPI}
}

@book{gelb1974applied,
  title={Applied optimal estimation},
  author={Gelb, Arthur and others},
  year={1974},
  publisher={MIT press}
}

@article{narayanan2025predictive,
  title={On the Predictive Capability of Dynamic Mode Decomposition for Periodic Solutions of Nonlinear Systems with Focus on Orbital Mechanics},
  author={Narayanan, Sriram and Mohamed, Mohamed Naveed Gul and Nayak, Indranil and Chakravorty, Suman and Kumar, Mrinal},
  journal={The Journal of the Astronautical Sciences},
  volume={72},
  number={3},
  pages={23},
  year={2025},
  publisher={Springer}
}

@inproceedings{narayanan2023iterative,
  title={An iterative scheme to learn system dynamics of space objects from partial state information},
  author={Narayanan, Sriram and Nayak, Indranil and Kumar, Mrinal},
  booktitle={AIAA SCITECH 2023 Forum},
  pages={0124},
  year={2023}
}

@article{balasingam2020battery,
  title={Battery management systems—Challenges and some solutions},
  author={Balasingam, Balakumar and Ahmed, Mostafa and Pattipati, Krishna},
  journal={Energies},
  volume={13},
  number={11},
  pages={2825},
  year={2020},
  publisher={MDPI}
}

@article{li2020lidar,
  title={Lidar for autonomous driving: The principles, challenges, and trends for automotive lidar and perception systems},
  author={Li, You and Ibanez-Guzman, Javier},
  journal={IEEE Signal Processing Magazine},
  volume={37},
  number={4},
  pages={50--61},
  year={2020},
  publisher={IEEE}
}

@inproceedings{mertens2008ground,
  title={Ground moving target tracking with context information and a refined sensor model},
  author={Mertens, Michael and Ulmke, Martin},
  booktitle={2008 11th International Conference on Information Fusion},
  pages={1--8},
  year={2008},
  organization={IEEE}
}

@inproceedings{doostmohammadian2024distributed,
  title={Distributed observer design for tracking platoon of connected and autonomous vehicles},
  author={Doostmohammadian, Mohammadreza and Rabiee, Hamid R},
  booktitle={2024 12th RSI International Conference on Robotics and Mechatronics (ICRoM)},
  pages={045--50},
  year={2024},
  organization={IEEE}
}

@article{yang2025data,
  title={Data-driven dynamic state estimation framework using a Koopman operator-based linear predictor},
  author={Yang, Deyou and Gao, Han and Chen, Zhe and Lv, Yanling and Wang, Lixin},
  journal={IEEE Access},
  volume={13},
  pages={31660--31670},
  year={2025},
  publisher={IEEE}
}

@article{netto2018robust,
  title={A robust data-driven Koopman Kalman filter for power systems dynamic state estimation},
  author={Netto, Marcos and Mili, Lamine},
  journal={IEEE Transactions on Power Systems},
  volume={33},
  number={6},
  pages={7228--7237},
  year={2018},
  publisher={IEEE}
}

@article{nayak2025temporally,
  title={Temporally consistent Koopman autoencoders for forecasting dynamical systems},
  author={Nayak, Indranil and Chakrabarti, Ananda and Kumar, Mrinal and Teixeira, Fernando L and Goswami, Debdipta},
  journal={Scientific Reports},
  volume={15},
  number={1},
  pages={22127},
  year={2025},
  publisher={Nature Publishing Group UK London}
}

@article{surana2016linear,
  title={Linear observer synthesis for nonlinear systems using Koopman operator framework},
  author={Surana, Amit and Banaszuk, Andrzej},
  journal={IFAC-PapersOnLine},
  volume={49},
  number={18},
  pages={716--723},
  year={2016},
  publisher={Elsevier}
}

@inproceedings{surana2016koopman,
  title={Koopman operator based observer synthesis for control-affine nonlinear systems},
  author={Surana, Amit},
  booktitle={2016 IEEE 55th Conference on Decision and Control (CDC)},
  pages={6492--6499},
  year={2016},
  organization={IEEE}
}

@article{surana2020koopman,
  title={Koopman operator framework for time series modeling and analysis},
  author={Surana, Amit},
  journal={Journal of Nonlinear Science},
  volume={30},
  number={5},
  pages={1973--2006},
  year={2020},
  publisher={Springer}
}

@article{aguirre2005using,
  title={Using data-driven discrete-time models and the unscented Kalman filter to estimate unobserved variables of nonlinear systems},
  author={Aguirre, Luis Antonio and Teixeira, Bruno Ot{\'a}vio S and T{\^o}rres, Leonardo Ant{\^o}nio B},
  journal={Physical Review E—Statistical, Nonlinear, and Soft Matter Physics},
  volume={72},
  number={2},
  pages={026226},
  year={2005},
  publisher={APS}
}

@book{stengel1994optimal,
  title={Optimal control and estimation},
  author={Stengel, Robert F},
  year={1994},
  publisher={Courier Corporation}
}

@book{haykin2004kalman,
  title={Kalman filtering and neural networks},
  author={Haykin, Simon},
  year={2004},
  publisher={John Wiley \& Sons}
}

@article{rahimi2015enhanced,
  title={Enhanced adaptive unscented Kalman filter for reaction wheels},
  author={Rahimi, Afshin and Kumar, Krishna Dev and Alighanbari, Hekmat},
  journal={IEEE Transactions on Aerospace and Electronic Systems},
  volume={51},
  number={2},
  pages={1568--1575},
  year={2015},
  publisher={IEEE}
}

@article{paranjape2026hybrid,
  title={A Hybrid Particle Gaussian Mixture Filtering Method for Cislunar Orbit Determination Under Extreme Uncertainty},
  author={Paranjape, Ishan and Hejmadi, Tarun and Mishra, Utkarsh Ranjan and Chakravorty, Suman},
  journal={arXiv preprint arXiv:2603.01428},
  year={2026}
}

@inproceedings{raihan2016particle,
  title={Particle gaussian mixture (pgm) filters},
  author={Raihan, D and Chakravorty, Suman},
  booktitle={2016 19th International Conference on Information Fusion (FUSION)},
  pages={1369--1376},
  year={2016},
  organization={IEEE}
}

@article{chen2018conditional,
  title={Conditional Gaussian systems for multiscale nonlinear stochastic systems: Prediction, state estimation and uncertainty quantification},
  author={Chen, Nan and Majda, Andrew J},
  journal={Entropy},
  volume={20},
  number={7},
  pages={509},
  year={2018},
  publisher={MDPI}
}

@article{raihan2018particle,
  title={Particle Gaussian mixture filters-II},
  author={Raihan, Dilshad and Chakravorty, Suman},
  journal={Automatica},
  volume={98},
  pages={341--349},
  year={2018},
  publisher={Elsevier}
}

@inproceedings{jones2014labeled,
  title={A labeled multi-Bernoulli filter for space object tracking},
  author={Jones, Brandon A and Vo, Ba-Ngu},
  booktitle={Proceedings of the 2014 AAS/AIAA Spaceflight Mechanics Meeting, Santa Fe, NM, USA},
  pages={26--30},
  year={2014}
}

@article{brunton2016discovering,
  title={Discovering governing equations from data by sparse identification of nonlinear dynamical systems},
  author={Brunton, Steven L and Proctor, Joshua L and Kutz, J Nathan},
  journal={Proceedings of the national academy of sciences},
  volume={113},
  number={15},
  pages={3932--3937},
  year={2016},
  publisher={National Academy of Sciences}
}

@article{karniadakis2021physics,
  title={Physics-informed machine learning},
  author={Karniadakis, George Em and Kevrekidis, Ioannis G and Lu, Lu and Perdikaris, Paris and Wang, Sifan and Yang, Liu},
  journal={Nature Reviews Physics},
  volume={3},
  number={6},
  pages={422--440},
  year={2021},
  publisher={Nature Publishing Group UK London}
}

@article{afshar2023extended,
  title={Extended Kalman filter-based observer design for semilinear infinite-dimensional systems},
  author={Afshar, Sepideh and Germ, Fabian and Morris, Kirsten},
  journal={IEEE Transactions on Automatic Control},
  volume={69},
  number={6},
  pages={3631--3646},
  year={2023},
  publisher={IEEE}
}

@article{pagani2017efficient,
  title={Efficient state/parameter estimation in nonlinear unsteady PDEs by a reduced basis ensemble Kalman filter},
  author={Pagani, Stefano and Manzoni, Andrea and Quarteroni, Alfio},
  journal={SIAM/ASA Journal on Uncertainty Quantification},
  volume={5},
  number={1},
  pages={890--921},
  year={2017},
  publisher={SIAM}
}

\end{document}